\documentclass[a4paper]{article}
\usepackage[english]{babel}
\usepackage{graphicx} 
\usepackage[T1]{fontenc}
\usepackage{csquotes}
\usepackage[backend=biber,
    giveninits=true,
    style=numeric,
    maxbibnames=10,
    sorting=nyt,
    date=year,
    eprint=false,
    url=false
]{biblatex} 

\DeclareSourcemap{
  \maps[datatype=bibtex, overwrite]{
    \map{
      \step[fieldset=editor, null]
    }
  }
}

\usepackage{amssymb}
\usepackage{amsxtra}
\usepackage{preamble}
\usepackage{todonotes}  
\usepackage{tabularx}
\usepackage{easytable}
\usepackage{mathtools}
\usepackage[affil-it]{authblk}
\usepackage[a4paper,
            bindingoffset=0.2in,
            left=1in,
            right=1in,
            top=1in,
            bottom=1in,
            footskip=.25in]{geometry}

\usepackage{hyperref}
\hypersetup{hypertexnames=false}

\title{On Stachura's cocycle}
\author{Arthur Massar%
    \thanks{\texttt{arthur.massar@uclouvain.be}}}
\affil{Institut de Recherche en Math\'ematique et Physique, Universit\'e Catholique de Louvain, Chemin du Cyclotron 2, 1348 Louvain-La-Neuve, Belgique}
\date{\today}

\begin{document}

\maketitle

\begin{abstract}
    Consider matched pairs of \lcgs \(D = G \bowtie H = G \bowtie K\) which share a common subgroup.
    We construct a unitary \(2\)-cocycle \(\Omega_H^K \in (\hat G \bicrossl H)^{\htensor 2}\) and an isomorphism of \lcqgs \((\hat G \bicrossl H)_{\Omega_H^K} \cong G \bicrossl K\), relating the bicrossed products of these matched pair.
    This extends Stachura's cocycle construction on \(\R \rtimes \R^{\times}\).
    Moreover if \(H\), \(K\) are normal subgroups which commute with each other, then \(\Omega_H^K\) is a quantum \(R\)-matrix and \(\hat G \bicrossl H\) is quasi-triangular.
    We apply these results to quantize triangular and quasi-triangular Poisson--Lie groups of translation type, and recover the global \(\Rcal\)-matrix of Weinstein--Xu in operator form.
\end{abstract}

\section{Introduction}
A unitary \(2\)-cocycle \(\Omega\) for a \lcqg \((M, \Delta)\) consists of a unitary operator \(\Omega \in M \htensor M\) which satisfies the \(2\)-cocycle equation
\begin{align}\label{eq: 2-cocycle}
    (\Omega \tensor 1) (\Delta \tensor \id)(\Omega) = (1 \tensor \Omega)(\id \tensor \Delta)(\Omega).
\end{align}
These are the operator algebraic analogue of Drinfel'd twists.
As their Hopf-algebraic counterpart, unitary \(2\)-cocycle play in important role in the deformation theory of \(M\)-module algebras.
After pioneering work of Rieffel \cite{rieffelDeformationQuantizationActions1993}, these deformations have been investigated in the smooth \cite{bieliavskyDeformationQuantizationActions2015}, \(C^*\) \cite{neshveyevDeformation$C^$algebrasCocycles2014}, and von Neumann categories \cite{decommerStandardConstructionCocycle2026}.
Moreover, de Commer showed that the pair \((M, \Omega \Delta(\cdot) \Omega^*)\) is a \lcqg, that is, that it admits left and right invariant nsf weights \cite{decommerGaloisObjectsCocycle2011}.
In general the construction of unitary \(2\)-cocycle is quite involved, see for example \cite{bieliavskyQuantizationSubgroupsAffine2021,bieliavskyQuantizationLocallyCompact2024,bieliavskyKohnNirenbergQuantization2027}.

In this paper we will be interested in constructing unitary \(2\)-cocycles on bicrossed products \(M = \hat G \bicrossl H\) of \lcgs, generalising Stachura's construction of a unitary dual \(2\)-cocycle \(\Omega\) on the \(ax+b\) group \(G = \R \rtimes \R^{\times}\) \cite{stachuraQuantum$axB$2013}.
His method relied on presenting \(G\) as two distinct matched pair \(G = \R^{\times} \bowtie \R = \R^{\times} \bowtie ((1,1) \R^{\times} (-1,1))\) which share a common subgroup \(\R^{\times} \leq G\).
He therefore conjectured that the cocycle twist \((W^*(G), \Omega \hat\Delta_{G}(\cdot)\Omega^*)\) was isomorphic to the quantum \(ax+b\) group of Baaj and Skandalis \cite{skandalisDualityLocallyCompact1991}, that is, to the bicrossed product \(\hat \R^{\times} \bicrossl ((1,1) \R^{\times} (-1,1))\).
This was later confirmed by Bielivasky--Gayral--Neshveyev--Tuset \cite{bieliavskyQuantizationSubgroupsAffine2021}.
Using similar methods, Stachura also constructed a unitary \(2\)-cocycle which relates the locally compact \(\kappa\)-Poincaré and \(\kappa\)-Euclidean groups \cite{stachuraKappaPoincare2019}.
These are bicrossed products coming from the matched pairs \(\SO_0(1,4) = N(\SO_0(1,3)) \bowtie AN = \SO(4) \bowtie AN\), and again the common subgroup \(AN \leq \SO_0(1,4)\) plays a key role.
Our main goal in this paper is to generalise Stachura's constructions to general matched pairs \(D = G \bowtie H = G \bowtie K\) of \lcgs.

We begin in \zcref{section: preliminaries} by quickly recalling the bicrossed product construction following \cite{vaesExtensionsLocallyCompact2003,baajNonSemiRegularQuantumGroups2003}, as well as the central ideas of the theory of Lie bialgebras of translation type and abelian approximations developed in \cite{massarPFTBicrossed25}, which become important in \zcref{section: triangular structure,section: quantum R-matrix}.

In section \zcref{section: stachuras cocycle} we consider matched pairs \(D = G \bowtie H = G \bowtie K\).
If we define Borel maps \(\Lrm^G_K : D \to G\), \(\Rrm^K : D \to K\) by \(d = \Lrm^G_K(d) \Rrm^K(d)\) for almost all \(d \in D\)
then \(\Rrm^K\) restricts to a \(G\)-equivariant measure class isomorphism \(\Rrm^K : H \to K\), see \zcref{proposition: double matched pairs are mutually decomposable}.
This provides an isomorphism of von Neumann algebras \(\tr{\Rrm}^K : W^*(G) \ltimes \Lrm^{\infty}(K) \to W^*(G) \ltimes \Lrm^{\infty}(H)\).
While \(\tr{\Rrm}^K\) is not a morphism a \lcqgs, there exists a unitary \(2\)-cocycle \(\Omega_H^K \in \hat G \bicrossl H\) which corrects for this discrepancy, as  is explained in our main theorem.
\begin{theorem}[{\zcref{theorem: Stachura's cocycle}}]
    The unitary operator \(\Omega^K_H \in \Ucal(\Lrm^2(G \times H \times G \times H))\) defined by
    \begin{align*}
        \Omega^K_H \xi(g_1, h_1, g_2, h_2) := \xi(\Lrm^G_K(\alpha_{g_2}(h_2)) g_1, h_1, g_2, h_2)
    \end{align*}
    satisfies the \(2\)-cocycle equation \zcref[noname]{eq: 2-cocycle}.
    Moreover, \(\tr{\Rrm}^K\) induces an isomorphism of \lcqgs
    \begin{align*}
        \tr{\Rrm}^K : \hat G \bicrossl K \to \left(\hat G \bicrossl H\right)_{\Omega_H^K}.
    \end{align*}
\end{theorem}

Let \(\Gcal = G \ltimes V\) be a semi-direct product with \(V\) abelian and set \(D = \hat V \rtimes G\).
Then the partial Fourier transform \(1 \tensor \Fcal_V : \Lrm^2(\Gcal) \cong \Lrm^2(G) \tensor \Lrm^2(V) \to \Lrm^2(G) \tensor \Lrm^2(\hat V)\) yields an isomorphism of \lcqgs \(\Fcal_V : (W^*(\Gcal), \hat \Delta_{\Gcal}) \to \hat G \bicrossl \hat V\), where \(\hat G \bicrossl \hat V\) denotes the bicrossed product for the trivial matched pair \(\hat V \rtimes G = D\).
In particular if \(D = G \bowtie H\) is another matched pair, we obtain a unitary dual \(2\)-cocycle
\begin{align*}
    \Omega^H_{\Gcal} := (\Fcal_V^* \tensor \Fcal_V^*) \Omega_{\hat V}^H (\Fcal_V \tensor \Fcal_V) \in W^*(\Gcal) \htensor W^*(\Gcal).
\end{align*}
We expand on this idea in \zcref{section: triangular structure} and show the equivalence with the cocycles constructed in \cite{bieliavskyQuantizationLocallyCompact2024}.
This results in a general strategy to quantize triangular Poisson--Lie groups of translation type.
\begin{corollary}[{\zcref{corollary: 2-cocycle from triangular Lie bialgebra of translation type}}]
    Let $(\Gfr = \gfr \ltimes V, r = r_{V,\gfr} + r_{\gfr,V})$ be a triangular Lie bialgebra of translation type.
    Then $\hfr = \{\xi + r^{\sharp}(\xi) : \xi \in V^*\} \subset \dfr := \gfr \ltimes V^*$ is a Lie subalgebra of $\dfr$.
    Suppose there exists a Poisson--Lie group $\Gcal = G \ltimes_{\rho} V$ integrating $\Gfr$ and a Lie subgroup $H \leq V^* \rtimes_{\rho^*} G =: D$ integrating $\hfr \leq \dfr = \Lie(D)$ such that $G \bowtie H = D$ forms a matched pair.
    Then the operator
    \[
        \Omega_\Gcal := (\Fcal_V^* \tensor \Fcal_V^*) \Omega_{V^*}^H (\Fcal_V \tensor \Fcal_V) \in W^*(\Gcal)^{\htensor 2}
    \]
    is a unitary dual $2$-cocycle on $\Gcal$.
\end{corollary}

We conclude this paper with \zcref{section: quantum R-matrix}, where we construct quasi-triangular bicrossed products as explained in the following theorem.
\begin{theorem}[{\zcref{theorem: quantum R-matrix from Stachura's cocycle}}]
    Consider semi-direct products \(D = G \ltimes P_+ = D \ltimes P_-\) such that \(P_+\), \(P_-\) commute with each other.
    Then \(\Omega_{P_+}^{P_-}\) is a quantum \(R\)-matrix for \(\hat G \bicrossl P_+\).
\end{theorem}

In the presence of a third matched pair \(D = G \bowtie H\), with \(H\) not necessarily normal, we obtain the quantum \(R\)-matrix \(\Rcal_H = (\Omega_H^{P_+})_{21}^* \Omega_H^{P_-}\) for \(\hat G \bicrossl H\).
This is an operator form of the \emph{global \(\Rcal\)-matrix} of Weinstein and Xu \cite{weinsteinClassicalSolutionsQYBE1992}, as explained in \zcref{rk: global R-matrix}.
We also describe a quantization strategy for quasi-triangular Poisson--Lie groups of translation type in \zcref{cor: quantization of quasi-triangular PL of TT}.

\section{Notations and preliminaries}\label{section: preliminaries}

We begin by setting some notations and recalling the bicrossed product construction as well as the key ideas concerning Lie bialgebras of translation type and abelian approximations.

We only consider \lcgs which are second countable, and assume they are equipped with a fixed left-invariant Haar measure.
We write \(G \ltimes_{\rho} V\) for the semi-direct product for a \emph{right} action \(\rho\) of \(G\) on \(V\), and \(V \rtimes_{\alpha} G\) for the semi-direct for a \emph{left} action \(\alpha\) of \(G\) on \(V\).
While \(G \ltimes_{\rho} V \cong V \rtimes_{\rho'} G\) for \(\rho'_g(v) := \rho(v)_{g^{-1}}\), the distinction between the two becomes important for \(V\) abelian when considering the partial Fourier transform
\begin{align*}
    \Fcal_V : \Lrm^2(G \ltimes_{\rho} V) \cong \Lrm^2(G) \tensor \Lrm^2(V) \to \Lrm^2(G) \tensor \Lrm^2(\hat V) \cong \Lrm^2(G \times \hat V),
\end{align*} 
since the isomorphism \(\Lrm^2(G \ltimes_{\rho} V) \cong \Lrm^2(G) \tensor \Lrm^2(V)\) depends on the choice of a decomposition of \(G \ltimes_{\rho} V\) in terms of \(G\) and \(V\).
The two obvious choices are \(G \ltimes_{\rho} V = \{g v : g \in G, v \in V\}\) and \(V \rtimes_{\rho'} G = \{v g = g \rho(v)_g : g \in G, v \in V\}\), which are slightly different.
We may write either \(G \ltimes V\) or \(V \rtimes G\) when this distinction is irrelevant.
If \(V\) is abelian, we let \(\hat \rho : G \times \hat V \to \hat V\) denote the dual \emph{left} action, determined by
\begin{align*}
    \la \rho(v)_g, \xi \ra = \la v, \hat \rho_g(\xi) \ra && \text{for } v \in V, \xi \in \hat V, g \in G.
\end{align*}

Suppose that \(f : (X, \mu) \to (Y, \nu)\) is a measurable map between measured spaces such that for every nullset \(N \subseteq Y\), the preimage \(f^{-1}(N)\) is also a nullset.
Then we write
\begin{align*}
    &\tr{f} : \Lrm^{\infty}(Y, \nu) \to \Lrm^{\infty}(X, \mu) \\
    &\tr{f}(\psi)(x) = \psi \circ f
\end{align*}
for the precomposition map.
If \(f\) is a measure class isomorphism, we may also write \(f_{*} := \tr{f}^{-1} : \Lrm^{\infty}(X, \mu) \to \Lrm^{\infty}(Y, \nu)\).

If \(V\) is a finite-dimensional real vector space, we write \(V_{\ab}\) for the abelian Lie algebra on \(V\).
We say that a Lie bialgebra \((\gfr, \gamma)\) is \emph{coboundary} if it admits an element \(r \in \gfr \tensor \gfr\) such that \(\gamma = \delta r\).
A coboundary Lie bialgebra \((\gfr, r)\) is \emph{quasi-triangular} if \(r\) satisfies the \emph{classical Yang--Baxter equation}
\begin{align}\label{eq: CYBE}
    [r_{12}, r_{13}] + [r_{12}, r_{23}] + [r_{13}, r_{23}] = 0;
\end{align}
It is \emph{triangular} if it is quasi-triangular and \(r\) is skew-symmetric.

\subsection{Bicrossed products}
We refer to \cite{vaesExtensionsLocallyCompact2003} and \cite{baajNonSemiRegularQuantumGroups2003} for details.
Let \(D\) be a \lcg.
A \emph{matched pair} in \(D\) consists of two closed subgroups \(G, H \leq D\) such that \(G \cap H = \{e_D\}\) and \(GH = \{g h : g \in G, h \in h\}\) has complement of measure \(0\) is \(D\).
In this case we write \(D = G \bowtie H\).
If \(D = G \bowtie H\) is a matched pair, we define Borel maps \(\Lrm^G_H : D \to G\) and \(\Rrm^H_G : D \to H\) by
\begin{align*}
    d = \Lrm^G_H(d) \Rrm^H_G(d) && \text{for almost all } d \in D.
\end{align*}
We omit the subscript if the other group is clear from the context.
For example, we may also write \(\Rrm^H\) for \(\Rrm^H_G\) if it is clear that the matched pair we consider is \(D = G \bowtie H\).
The maps \(\Lrm^G_H\) and \(\Rrm^H_G\) satisfy many equations.
For example, we have
\begin{align*}
    \Lrm^G_H(d_1 d_2) = \Lrm^G_H(d_1) \Lrm^G_H(\Rrm^H_G(d_1) \Lrm^G_H(d_2)) && \text{for almost all } d_1, d_2 \in D.
\end{align*}
These equations will be used throughout the text without explicit mention since they follow immediately from the associativity of the group law of \(D\) together with the definition of \(\Lrm^G_H\), \(\Rrm^H_G\).

The \emph{dressing transformations} of a matched pair \(D = G \bowtie H\) are the Borel actions \(\alpha : G \times H \to H\) and \(\beta : H \times G \to G\) determined by
\begin{align*}
    h g^{-1} = \beta_h(g)^{-1} \alpha_g(h) && \text{for almost all } g \in G, h \in H.
\end{align*}
Clearly we have \(\alpha_g(h) = \Rrm^H(h g^{-1})\) and \(\beta_h(g) = \Lrm^G(h g^{-1})^{-1} = \Rrm^G(g h^{-1})\).

\begin{definition}
    Consider a matched pair \(D = G \bowtie H\).
    Then the bicrossed product \(\hat G \bicrossl H\) is the \lcqg determined by the following data:
    \begin{enumerate}
        \item The underlying von Neumann algebra is the crossed product \(W^*(G) \ltimes_{\alpha} \Lrm^{\infty}(H)\).
            That is, it is the von Neumann subalgebra of \(\Bcal(\Lrm^2(G)) \htensor \Lrm^{\infty}(H)\) generated by
            \begin{align*}
                W^*(G) \tensor 1 && \text{and} && \tr{\alpha}(\Lrm^{\infty}(H)).
            \end{align*}
        \item The multiplicative unitary \(W_G^H \in \Bcal(\Lrm^2(G \times H \times G \times H))\) defined by
            \begin{align*}
                W_G^H \xi(g_1, h_1, g_2, h_2) := \xi(\beta_{\alpha_{g_1}(h_1)^{-1} h_2}(g_2) g_1, h_1, g_2, \alpha_{g_1}(h_1)^{-1} h_2).
            \end{align*}
        \item The coproduct \(\Delta_G^H(x) := W_G^{H*} (1 \tensor x) W_G^H\) for all \(x \in W^*(G) \ltimes_{\alpha} \Lrm^{\infty}(H)\).
    \end{enumerate}
\end{definition}
We may write \(W^H\) for \(W^H_G\) or \(\Delta^H\) for \(\Delta^H_G\) when there is no ambiguity.
By \cite[Proposition~2.4]{vaesExtensionsLocallyCompact2003}, we have
\begin{align}\label{eq: bicrossed coproduct alpha f}
    \Delta^H(\tr{\alpha}(f)) = (\tr{\alpha} \tensor \tr{\alpha})(\Delta_H(f)) && \text{for all } f \in \Lrm^{\infty}(H).
\end{align}
From \cite[Lemma~2.3]{vaesExtensionsLocallyCompact2003}, we see that
\begin{align}\label{eq: bicrossed coproduct W G}
    \Delta^H(x \tensor 1) = [(\id \tensor \tr{\beta}) \hat W^*_G]_{143}\, x_3\, [(\id \tensor \tr{\beta}) \hat W_G]_{143}
\end{align}
for all \(x \in W^*(G)\).
In particular,
\begin{align}\label{eq: bicrossed coproduct lambda g}
    \begin{split}
    \Delta^H(\lambda_{g_0} \tensor 1)\xi(g_1, h_1, g_2, h_2)
    &= [(\id \tensor \tr{\beta}) \hat W_G]_{143}\xi(\beta_{h_2}(g_2)^{-1} g_1, h_1, g_0^{-1} g_2, h_2) \\
    &= \xi(\beta_{\alpha_{g_2}(h_2)}(g_0^{-1}) g_1, h_1, g_0^{-1} g_2, h_2).
    \end{split}
\end{align}

\subsection{Lie bialgebras of translation type}
We now turn our attention to Lie bialgebras of translation type (without cocycles).
These are the semi-classical analogue of the bicrossed product, see \cite{massarPFTBicrossed25}.
\begin{definition}
    Consider Lie algebras \(\gfr, \hfr\) together with representations \(\alpha : \gfr \to \gl(\hfr)\) and \(\beta : \hfr \to \gl(\gfr)\).
    If the semi-direct products \(\Gfr := \gfr \ltimes_{\alpha^{\flat}} \hfr^*_{\ab}\) and \(\Hfr := \hfr \ltimes_{\beta^{\flat}} \gfr^*_{\ab}\) form Lie bialgebras which are dual to each other with respect to the canonical pairing
    \begin{align*}
        &\la -, -\ra : \Gfr \times \Hfr \to \R \\
        &\la X + \eta, Y + \xi \ra := \la X, \xi \ra + \la Y, \eta \ra && \text{for all } X \in \gfr, Y \in \hfr, \xi \in \gfr^*, \eta \in \hfr^*,
    \end{align*}
    then we say that \(\Gfr\), \(\Hfr\) are \emph{Lie bialgebras of translation type}.
\end{definition}
In general we may also consider extensions \(\hfr^*_{\ab} \to \Gfr \to \gfr\), but we will restrict ourselves to semi-direct products in this paper.
As was already observed by Majid \cite[Proposition~8.3.3]{majidFoundationsQuantumGroup1995}, Lie bialgebras of translation type are in correspondence with double Lie algebras \(\dfr = \gfr + \hfr\).
Under this correspondence, the bracket of \(\dfr\) is given by
\begin{align*}
    [X_1 + Y_1, X_2 + Y_2]_{\dfr} = [X_1, X_2]_{\gfr} + [Y_1, Y_2]_{\hfr} + \alpha_{X_1} Y_2 - \alpha_{X_2} Y_1 + \beta_{Y_1} X_2 - \beta_{Y_2} X_1.
\end{align*}
In fact, the double of \(\Gfr\) is the Lie algebra \(\Dfr = \dfr \ltimes_{\ad^{\flat}} \dfr^*_{\ab}\).

Consider a semi-direct product \(\Gfr = \gfr \ltimes V_{\ab}\).
We can characterise some of the coboundary elements \(r \in \Gfr \tensor \Gfr\) which give rise to a Lie bialgebra structure of translation type on \(\Gfr\) as follows.
\begin{proposition}\label{prop: coboundary of TT}
    Consider a coboundary Lie bialgebra \((\Gfr = \gfr \ltimes V_{\ab}, r)\).
    If \(r\) decomposes as
    \begin{align*}
        r = r_{\gfr,V} + r_{V,\gfr} && r_{\gfr,V} \in \gfr \tensor V, r_{V, \gfr} \in V \tensor \gfr,
    \end{align*}
    then \((\Gfr, \delta r)\) is a Lie bialgebra of translation type.
\end{proposition}
For this reason, a coboundary element \(r \in \Gfr \tensor \Gfr\) of the above form is also said to be \emph{of translation type}.

Consider a Lie bialgebra of translation type \((\Gfr = \gfr \ltimes \hfr^*_{\ab}, \Hfr = \hfr \ltimes \gfr^*_{\ab})\) with a coboundary structure \(r = r_{\gfr, \hfr^*} + r_{\hfr^*,\gfr}\).
As usual, we write \(r_+ := r\) and \(r_- := -r_{21}\).
We define maps \(j_{\pm} : \hfr \to \dfr : j_{\pm}(Y) := Y - r_{\pm}^{\sharp}(Y)\) and set \(\pfr_{\pm} := j_{\pm}(\hfr)\).
These subspaces give additional structure to \(\dfr\), as explained in the following proposition.
\begin{proposition}[{\cite[Corollary~5.7]{massarPFTBicrossed25}}]\label{prop: structure of coboundary lie bialgs of TT}
    The map \(j_{\pm}\) is a \(\gfr\)-equivariant splitting of the sequence \(\gfr \to \dfr \to \hfr\), so that \([\gfr, \pfr_{\pm}]_{\dfr} \subseteq \pfr_{\pm}\).
    Moreover we have \([\pfr_+, \pfr_-]_{\dfr} \subseteq \gfr\).
    In particular,
    \begin{enumerate}
        \item If \(r\) is skew-symmetric, then \(\pfr_+ = \pfr_- =: \pfr\) and \([\pfr, \pfr]_{\dfr} \subseteq \gfr\);
        \item If \(r\) is quasi-triangular, then \(\pfr_+\) and \(\pfr_-\) are ideals and \([\pfr_+, \pfr_-]_{\dfr} = 0\);
        \item If \(r\) is triangular, then \(\pfr_+ = \pfr_- =: \pfr\) is an abelian ideal and \(\dfr \cong \gfr \ltimes_{\alpha} \hfr_{\ab}\).
    \end{enumerate}
\end{proposition}

\begin{example}
    Let \((\gfr, \gamma)\) be any Lie bialgebra and write \(\hfr = \gfr^*\) for its dual.
    Then their double \(\dfr = \gfr + \hfr\) is a double Lie algebra, and hence it corresponds to Lie bialgebras of translation type \(\Gfr, \Hfr\).
    Explicitly, we have
    \begin{align*}
        &\Gfr = \gfr \ltimes_{\ad} \gfr_{\ab}; \\
        &\Hfr = \hfr \ltimes_{\ad} \hfr_{\ab}.
    \end{align*}
    If \(r \in \gfr \wedge \gfr\) is a coboundary structure, then \(\Gfr\) is also coboundary with \(r_{\Gfr} = r_{14} + r_{23}\).
    If \(r\) is triangular or quasi-triangular, then so is \(r_{\Gfr}\).
    In that case, \zcref{prop: structure of coboundary lie bialgs of TT} recovers well-known results on the structure of the double of quasi-triangular Lie bialgebras: That \(\dfr\) admits ideals \(\pfr_+, \pfr_-\) which commute with each other \cite[Theorem~2.6]{weinsteinClassicalSolutionsQYBE1992}.
\end{example}

\begin{example}\label{example: crossed module of lie algs}
    Let \(\gfr\), \(\hfr\) be finite dimensional Lie algebras equipped with an action \(\alpha : \gfr \times \hfr \to \hfr\) by derivations.
    A \emph{crossed  module} for \(\gfr, \hfr\) is a Lie algebra homomorphism \(\mu : \hfr \to \gfr\) which satisfies
    \begin{align*}
        [X, \mu(Y)] &= \mu(\alpha_X Y); \\
        \alpha_{\mu(Y)}(Y') &= [Y, Y']
    \end{align*}
    for all \(X \in \gfr\), \(Y, Y' \in \hfr\).
    In this case, \(\Gfr = \gfr \ltimes_{\alpha^{\flat}} \hfr^*_{\ab}\) is a quasi-triangular Lie bialgebra of translation type with \(r\)-matrix
    \begin{align*}
        r := \sum_{i = 1}^n Y_i^* \tensor \mu(Y_i),
    \end{align*}
    where \(\{Y_1, \dots, Y_n\} \subset \hfr\) is any basis of \(\hfr\) and \(\{Y_1^*, \dots, Y_n^*\} \subset \hfr^*\) denotes its dual basis.
    Indeed, a straightforward computation shows that \(r\) satisfies the classical Yang--Baxter equation \zcref[noname]{eq: CYBE} and that its symmetric component \(r_s = \frac{1}{2} (r + r_{21})\) is \(\ad\)-invariant, hence \(r\) is a quasi-triangular \(r\)-matrix.
    Then \zcref{prop: coboundary of TT} concludes that \((\Gfr, r)\) is of translation type.
    We refer to \cite{wagemannCrossedModules2021} for a more extensive discussion of crossed modules.
\end{example}

\begin{example}
    We describe an important special case of \zcref{example: crossed module of lie algs}.
    Let \(\hfr\) be any Lie algebra and set \(\gfr := \der(\hfr)\) acting on \(\hfr\) in the obvious ways.
    Then the adjoint representation \(\ad : \hfr \to \gfr\) is a crossed module of Lie algebras, which we refer to as the \emph{canonical crossed module} of \(\hfr\).
\end{example}

\begin{example}\label{example: post-Lie algebra}
    A \emph{post-Lie algebra} consists of two Lie brackets \([-, -]\) and \(\{-, -\}\) on the same vector space \(V\) together with a bilinear map \(\triangleright : V \times V \to V\) such that the following equations are satisfied for all \(X, Y, Z \in V\):
    \begin{align*}
        X \triangleright Y - Y \triangleright X &= [X, Y] - \{X, Y\}; \\
        [X, Y] \triangleright Z &= X \triangleright (Y \triangleright Z) - Y \triangleright (X \triangleright Z); \\
        X \triangleright \{Y, Z\} &= \{X \triangleright Y, Z\} + \{Y, X \triangleright Z\}.
    \end{align*}
    In particular we see that \(L_X := X \triangleright \cdot\) is a derivation of \((V, \{-, -\})\) for all \(X \in V\).
    We let \(\hfr = (V, [-, -])\) and \(\nfr = (V, \{-, -\})\) denote the two different Lie algebra structures on \(V\), and set \(\gfr = \der(\nfr)\), \(\dfr := \gfr \ltimes \nfr\).
    The map \(j : \hfr \to \dfr : j(Y) := Y + L_Y\) is a Lie algebra embedding and we obtain a decomposition \(\dfr = \gfr + \hfr\), see \cite[Proposition~2.11~\&~2.12]{burdeAffineActionsLie2012}.
    For \(\phi \in \gfr\) and \(Y \in \hfr\), we compute
    \begin{align*}
        [\phi, j(Y)]_{\dfr} = \phi(Y) + [\phi, L_Y] = j(\phi(Y)) + [\phi, L_Y] - L_{\phi(Y)}.
    \end{align*}
    The dressing actions are \(\alpha_{\phi} Y := \phi(Y)\) and \(\beta_Y \phi := [L_Y, \phi] + L_{\phi(Y)}\), and therefore \(\Gfr = \gfr \ltimes \nfr^*_{\ab}\) is a Lie bialgebra of translation type with dual \(\Hfr = \hfr \ltimes_{\beta^{\flat}} \gfr^*_{\ab}\).
    We define
    \begin{align*}
        r = \sum_{i = 1}^n Y_i^* \wedge L_{Y_i} + Y_i^* \tensor \ad^{\nfr}_{Y_i} \in \Gfr \tensor \Gfr,
    \end{align*}
    where \(\{Y_1, \dots, Y_n\} \subset \hfr\) is a basis of \(\hfr\) and \(\{Y_1^*, \dots, Y_n^*\} \subset \hfr^*\) denotes its dual basis.
    In particular we have
    \begin{align*}
        &  r^{\sharp}_+(Y) = L_Y + \ad^{\nfr}_Y;
        && r^{\sharp}_-(Y) = L_Y; \\
        &  r^{\sharp}_+(\theta)(Y) = -\theta(L_Y);
        && r^{\sharp}_-(\theta)(Y) = -\theta(L_Y + \ad^{\nfr}_Y)
    \end{align*}
    for all \(\theta \in \gfr^*\), \(Y \in \hfr\).
    By applying the equations in \cite{burdeAffineActionsLie2012} one can verify that \(\ad^{\flat}_{r^{\sharp}_+(x)} y - \ad^{\flat}_{r^{\sharp}_{-}(y)} x = [x, y]_{\Hfr}\) so that \(r\) is a coboundary structure.
    Moreover \(r^{\sharp}_{\pm} : \Hfr \to \Gfr\) are both Lie algebra homomorphisms, and hence \(r\) is quasi-triangular \cite{kosmann-schwarzbachLieBialgebrasPoisson2004}.
\end{example}

\subsection{Abelian approximations}
Abelian approximations allow us to bridge the gap between bicrossed products and Lie bialgebras of translation type.
\begin{definition}[{\cite[Definition~4.1]{massarPFTBicrossed25}}]
    Consider a matched pair \(G \bowtie H = D\).
    An \emph{abelian approximation} of \(H\) consists of a linear right action \(\rho : V \times G \to V\) on an abelian locally compact group \(V\) together with a \(G\)-equivariant measure class isomorphism \(\eta_H : H \to \hat V\).
    Here \(\hat V\) is equipped with the dual left action \(\hat \rho : G \times \hat V \to \hat V\).
    The semi-direct product \(\Gcal = G \ltimes_{\rho} V\) is the \emph{classical limit} of \(\eta_H\).
\end{definition}

An abelian approximation \(\eta_H : H \to \hat V\) provides a sequence of isomorphisms of von Neumann algebras
\begin{align*}
    \Fcal_H : W^*(G) \ltimes_{\alpha} \Lrm^{\infty}(H) \xrightarrow{\eta_{H*}} W^*(G) \ltimes_{\hat \rho} \Lrm^{\infty}(\hat V) \xrightarrow{\Fcal_V^*} W^*(\Gcal).
\end{align*}
We call \(\Fcal_H\) the \emph{Poisson--Fourier \(\frac{1}{2}\)-transform} associated to \(\eta_H\).
We now transport the coproduct \(\Delta^H\) on \(W^*(G) \ltimes_{\alpha} \Lrm^{\infty}(H)\) to a new coproduct \(\hat \Delta_{\Gcal}^H\) on \(W^*(\Gcal)\), so that \(\Fcal_H\) becomes an isomorphism of \lcqgs
\begin{align*}
    \Fcal_H : \hat G \bicrossl H \to (W^*(\Gcal), \hat \Delta_{\Gcal}^H).
\end{align*}
We say that \((W^*(\Gcal), \hat \Delta_{\Gcal}^H)\) is the quantization of \((W^*(\Gcal), \hat \Delta_{\Gcal})\) associated with \(\eta_H\).

We quickly describe two important classes of examples, which we will expand upon in \zcref{section: triangular structure,section: quantum R-matrix}, with many more to be found in \cite{massarPFTBicrossed25}.

\begin{example}[{\cite[Section~6.4]{massarPFTBicrossed25}}]
    Consider a semi-direct product \(\Gcal = G \ltimes V\) with \(V\) abelian, and suppose we have an essential bijective \(1\)-cocycle \(\phi : G \to \hat V\).
    Then \(D = G \ltimes \hat V\) decomposes as a matched pair \(D = G \bowtie G_{\phi}\), where \(G_{\phi} = \{\phi(g) g : g \in G\} \subseteq D\) is the section of \(D \to G\) determined by \(\phi\).
    Then \(\eta_G : G \to \hat V : \eta_G(g) := \phi(g^{-1})\) is an abelian approximation for \(D = G \bowtie G_{\phi}\).
\end{example}

\begin{example}
    Let \(\mu : \hfr \to \gfr\) be a crossed module of finite dimensional Lie algebras.
    Then this data integrates to a crossed module of Lie groups \(\del : H \to G\).
    That is, \(G\) acts on \(H\) by automorphisms, and \(\del : H \to G\) is a Lie group homomorphism which satisfies
    \begin{align*}
        \del(g \cdot h) &= g \del(h) g^{-1}; \\
        \del(h) \cdot h' &= h h' h^{-1}.
    \end{align*}
    If \(H\) is an exponential Lie group, then \(\exp : \hfr \to H\) is a \(G\)-equivariant diffeomorphism.
    In particular, \(\eta_H := \exp^{-1} : H \to \hfr\) is an abelian approximation for the matched pair \(D = G \ltimes H\).
\end{example}

\section{Stachura's cocycle}\label{section: stachuras cocycle}
Consider two matched pairs \(D = G \bowtie H = G \bowtie K\) and assume that \(D \setminus GH = \emptyset\).
We write $(\alpha^H, \beta^H)$ and $(\alpha^K, \beta^K)$ for the dressing transformations of $D = G \bowtie H$ and $D = G \bowtie H$ respectively.
We also define the projections $\Lrm^G_{H}, \Lrm^G_{K} : D \to G$, $\Rrm^{H} : D \to H$, and $\Rrm^{K} : D \to K$ by
\begin{equation*}
    \Lrm^G_{H}(d) \Rrm^{H}(d) = d = \Lrm^G_{K}(d) \Rrm^{K}(d)
\end{equation*}
for almost every $d \in D$, as described in the preliminaries.
Then \(\Rrm^H : D \to H\) restricts to a measure class isomorphism \(\Rrm^H|_K : K \to H\).
We abuse notations slightly and also write \(\Rrm^H = \Rrm^H|_K\) for the restrictions.
The map \(\Rrm^H : K \to H\) is \(G\)-equivariant, since
\begin{align*}
    \Rrm^H(\alpha_g^K(k)) = \Rrm^H(\Rrm^K(k g^{-1}))
    = \Rrm^H(k g^{-1}) = \Rrm^H(\Rrm^H(k) g^{-1}) = \alpha^H_g(\Rrm^H(k))
\end{align*}
for almost every \(g \in G, k \in K\).
In particular we get an isomorphism of crossed product von Neumann algebras
\begin{align*}
    \tr{\Rrm}^H : W^*(G) \ltimes \Lrm^{\infty}(H) \to W^*(G) \ltimes \Lrm^{\infty}(K).
\end{align*}
In general, \(\tr{\Rrm}^H\) will \emph{not} be compatible with the coproducts \(\Delta^H\) and \(\Delta^K\).
To correct for this we will need to twist \(\Delta^H\) by a unitary \(2\)-cocycle \(\Omega_H^K \in (\hat G \bicrossl H)^{\htensor 2}\), so that \(\tr{\Rrm}^H\) intertwines \(\Omega_H^K \Delta^H(\cdot) \Omega_H^{K*}\) with \(\Delta^K\).
We refer to \(\Omega_H^K\) as \emph{Stachura's cocycle} since he was the first to describe this cocycle for \(D = \R \rtimes \R^{\times}\) \cite{stachuraQuantum$axB$2013} and \(D = \SO_0(1,n)\) \cite{stachuraKappaPoincare2019}.

Our first goal will be to remove the assumption \(D \setminus GH = \emptyset\) from the above discussion.
In this case the restriction \(\Rrm^H|_K : K \to H\) still makes sense thanks to the following lemma.
\begin{lemma}\label{proposition: double matched pairs are mutually decomposable}
    Consider two matched pairs \(D = G \bowtie H = G \bowtie K\).
    Then the sets $H_K := H \cap GK$ and $K_H := K \cap GH$ have complement of measure $0$ in $H$ and $K$ respectively.
\end{lemma}
\begin{proof}
    We prove that $H_K$ has complement of measure $0$ in $H$, and the other statement follows by symmetry.
    By the Lusin--Souslin theorem \cite[Theorem~15.1]{kechrisClassicalDescriptiveSet1995}, the subset \(GK \subseteq D\) is Borel, and hence $N := D \setminus GK$ and \(H \cap N = H \setminus H_K\) are also Borel.
    Note that $G N = N$.
    Indeed, if $gn \in GK$ for some $g \in G, n \in N$, then $n \in g^{-1} GK = GK$ and we have a contradiction.
    Thus $G (N \cap H) \subseteq N$ is a nullset.
    By \cite[Proposition~3.2]{baajNonSemiRegularQuantumGroups2003}, the map $\mu : G \times H \to D : \mu(g, h) = gh$ is a measure class isomorphism.
    Therefore $G \times (N \cap H) = \mu^{-1}(G (N \cap H))$ has measure $0$ in $G \times H$, and $N \cap H = H_K$ must have measure $0$ in $H$.
\end{proof}

By \zcref{proposition: double matched pairs are mutually decomposable}, we can restrict $\Rrm^H : D \to H$ to a well-defined Borel map $\Rrm^H|_K : K \to H$.
We will abuse notations slightly and write $\Rrm^H = \Rrm^H|_K: K \to H$.
Similarly, we have restrictions $\Rrm^K : H \to K$, $\Lrm^G_H : K \to G$, and $\Lrm^G_K : H \to G$.
Applying \cite[Proposition~3.2]{baajNonSemiRegularQuantumGroups2003}, we see that $\Rrm^H$ is a $G$-equivariant measure class isomorphism and hence induces an isomorphism of crossed product von Neumann algebras
\begin{equation*}
    \tr{\Rrm}^{H} : W^*(G) \ltimes_{\alpha^H} \Lrm^{\infty}(H) \cong W^*(G) \ltimes_{\alpha^K} \Lrm^{\infty}(K).
\end{equation*}

\begin{theorem}[Stachura's cocycle]\label{theorem: Stachura's cocycle}
    Consider two matched pairs $G \bowtie H = G \bowtie K = D$ with dressing transformations $(\alpha^H, \beta^H)$ and $(\alpha^K, \beta^K)$ respectively.
    Then the unitary operator $\Omega_H^K \in (\hat G \bicrossl H)^{\htensor 2}$ determined by
    \begin{align} \label{equation: Stachura's cocycle}
        \Omega_H^K \xi(g_1, h_1, g_2, h_2) = \xi\left(
                \Lrm^G_K(\alpha^H_{g_2}(h_2)) g_1,
                h_1, g_2, h_2\right),
    \end{align}
    satisfies the $2$-cocycle equation
    \begin{equation}\label{equation: 2-cocycle}
        (\Omega_H^K \tensor 1) (\Delta^H \tensor \id)(\Omega_H^K)
        = (1 \tensor \Omega_H^K) (\id \tensor \Delta^H)(\Omega_H^K).
    \end{equation}
    Moreover, $\Rrm^{H}$ induces an isomorphism of \lcqgs
    \begin{equation*}
        \tr{\Rrm}^{H} : (\hat G \bicrossl H)_{\Omega_H^K} \cong \hat G \bicrossl K.
    \end{equation*}
\end{theorem}
\begin{proof}
    Let us define the operator
    \begin{align*}
        \Ocal \xi(g, h) := \xi\left(\Lrm^G_K(h) g, h\right) && \text{for } \xi \in \Lrm^2(G \times H).
    \end{align*}
    Clearly $\Ocal$ is a unitary operator which commutes with $1 \tensor \Lrm^{\infty}(H)$ and $\rho_g \tensor 1$ for all $g \in G$.
    Hence $\Ocal \in W^*(G) \htensor \Lrm^{\infty}(H)$, and
    \begin{align*}
        \Omega_H^K = \left[(\id \tensor \tr{\alpha}^H) \Ocal\right]_{134} \in W^*(G) \htensor 1 \htensor \tr{\alpha}^H(\Lrm^{\infty}(H)) \subset \left(\hat G \bicrossl H\right)^{\htensor 2}.
    \end{align*}

    We begin by showing that $\Omega_H^K$ is a $2$-cocycle.
    By \zcref{eq: bicrossed coproduct W G}, we have
    \begin{align*}
        (\Delta^H \tensor \id)(\Omega_H^K)
            =[(\id \tensor \tr{\beta}^H)\hat W_G^*]_{143} \Omega^K_{H3456} [(\id \tensor \tr{\beta}^H)\hat W_G]_{143}.
    \end{align*}
    Now choose any $\xi \in C_c(G \times H \times G \times H \times G \times H)$.
    Composing with $(\Omega_H^K \tensor 1)$, we get
    \begin{align*}
        &(\Omega_H^K \tensor 1) (\Delta^H \tensor \id)(\Omega_H^K)
            \, \xi (g_1, h_1, g_2, h_2, g_3, h_3) \\
        &= (\Delta^H \tensor \id)(\Omega_H^K)
            \, \xi \left(\Lrm^G_{K}(\alpha^H_{g_2}(h_2))g_1, h_1, g_2, h_2, g_3, h_3\right) \\
        &= \Omega_{H3456}^K [(\id \tensor \tr{\beta}^H)\hat W_G]_{143}
            \, \xi\left(\beta^H_{h_2}(g_2)^{-1} \Lrm^G_{K}(\alpha^H_{g_2}(h_2)) g_1, h_1, g_2, h_2, g_3, h_3\right) \\
        &= (\id \tensor \tr{\beta}^H)(\hat W_G)_{143}
            \, \xi\left(
                    \beta^H_{h_2}(g_2)^{-1} \Lrm^G_{K}(\alpha^H_{g_2}(h_2))g_1,
                    h_1,
                    \Lrm^G_{K}(\alpha^H_{g_3}(h_3)) g_2,
                    h_2, g_3, h_3\right) \\
        &= \xi\left(\beta^H_{h_2}\left(\Lrm^G_{K}(\alpha^H_{g_3}(h_3))g_2\right) \beta^H_{h_2}(g_2)^{-1} \Lrm^G_K(\alpha^H_{g_2}(h_2)) g_1, h_1, \Lrm^G_{K}(\alpha^H_{g_3}(h_3))g_2, h_2, g_3, h_3\right) \\
        &= \xi\left(\beta^H_{\alpha^H_{g_2}(h_2)}\left(\Lrm^G_{K}(\alpha^H_{g_3}(h_3))\right) \Lrm^G_{K}(\alpha^H_{g_2}(h_2)) g_1, h_1, \Lrm^G_{K}(\alpha^H_{g_3}(h_3)) g_2, h_2, g_3, h_3\right).
    \end{align*}
    We compute the right hand side of \zcref{equation: 2-cocycle}.
    Since $\Omega_H^K \in W^*(G) \htensor \alpha^H(\Lrm^{\infty}(H)) \subset (\hat G \bicrossl H)^{\htensor 2}$, we can use \zcref{eq: bicrossed coproduct alpha f} to get
    \begin{align*}
        (\id \tensor \Delta^H)(\Omega_H^K)
        = \left[\left(\id \tensor (\tr{\alpha}^H \tensor \tr{\alpha}^H) \Delta_H\right)\Ocal\right]_{13456}.
    \end{align*}
    Therefore we have
    \begin{align*}
        &(1 \tensor \Omega_H^K) (\id \tensor \Delta^H)(\Omega_H^K) \xi(g_1, h_1, g_2, h_2, g_3, h_3) \\
        &= (\id \tensor \Delta^H)(\Omega_H^K)
            \xi\left(g_1, h_1, \Lrm^G_{K}(\alpha^H_{g_3}(h_3)) g_2, h_2, g_3, h_3\right) \\
        &= \xi\left(\Lrm^G_{K}\left(\alpha^H_{\Lrm^G_{K}(\alpha^H_{g_3}(h_3))g_2}(h_2) \alpha^H_{g_3}(h_3)\right) g_1, h_1, \Lrm^G_K(\alpha^H_{g_3}(h_3))g_2, h_2, g_3, h_3\right).
    \end{align*}
    The dressing transformations $(\alpha^H, \beta^H)$ are characterised by the equation $g h^{-1} = \alpha_g(h)^{-1} \beta_h(g)$, which is equivalent to $\alpha_g(h) g = \beta_h(g) h$.
    Therefore we obtain the relation
    \begin{align*}
        \Lrm^G_K\left(\alpha^H_{\Lrm^G_{K}(h_3')}(h_2') h_3'\right)
        &= \Lrm^G_K\left(\alpha^H_{\Lrm^G_{K}(h_3')}(h_2') \Lrm^G_{K}(h_3')\right) \\
        &= \Lrm^G_{K}\left(\beta_{h_2'}(\Lrm^G_{K}(h_3')) h_2'\right) \\
        &= \beta_{h_2'}\left(\Lrm^G_{K}(h_3')\right) \Lrm^G_{K}(h_2')
    \end{align*}
    for almost every $h'_2, h_3' \in H$.
    Plugging in  $h'_2 = \alpha_{g_2}(h_2)$ and $h'_3 = \alpha_{g_3}(h_3)$ allows us to conclude.

    We now prove that $\Rrm^{H}$ induces an isomorphism of \lcqgs.
    We need to verify the equation
    \begin{equation}\label{equation: bicrossed product isom}
        (\tr{\Rrm}^{H} \tensor \tr{\Rrm}^{H})(\Omega_H^K \Delta^H(x) {\Omega_H^K}^*) = \Delta^K(\tr{\Rrm}^{H}(x))
    \end{equation}
    for all $x \in \hat G \bicrossl H$
    Firstly, note that $\Lrm^G_{K}(\Rrm^{H}(k)) = \Lrm^G_{K}(\Lrm^G_{H}(k)^{-1} k) = \Lrm^G_{H}(k)^{-1}$ for almost every $k \in K$.
    In particular we have
    \begin{align}\label{eq: cocycle inverse}
        (\tr{\Rrm}^{H} \tensor \tr{\Rrm}^{H})(\Omega_H^K)
        = (\tr{\Rrm}^{H} \tensor \tr{\Rrm}^{H}) [(\id \tensor \tr{\alpha}^H)\Ocal]_{134}  
        = [(\id \tensor \tr{\alpha}^K \tr{\Rrm}^{H}) \Ocal]_{134} 
        = [(\id \tensor \tr{\alpha}^K)\tilde \Ocal^*]_{134},
    \end{align}
    where \(\tilde \Ocal\xi(g, k) := \xi(\Lrm^G_H(k) g, k)\).
    We verify \zcref{equation: bicrossed product isom} for elements $\alpha^H(f), f \in \Lrm^{\infty}(G)$:
    \begin{align*}
        &(\tr{\Rrm}^{H} \tensor \tr{\Rrm}^{H})(\Omega_H^K \Delta^H(\tr{\alpha}^H(f)) {\Omega_H^K}^*) \xi(g_1, k_1, g_2, k_2) \\
        &= [(\id \tensor \tr{\alpha}^K)\tilde \Ocal^*]_{134}
            (\tr{\alpha}^K\tr{\Rrm}^{H} \tensor \tr{\alpha}^K\tr{\Rrm}^{H})(\Delta_H)(f)
            [(\id \tensor \tr{\alpha}^K)\tilde \Ocal]_{134}
            \, \xi(g_1, k_1, g_2, k_2) \\
        &= f\left(
                \Rrm^{H}(\alpha^K_{\Lrm^G_{H}(\alpha^K_{g_2}(k_2))^{-1}g_1}(k_1)) \Rrm^{H}(\alpha^K_{g_2}(k_2))
            \right) \xi(g_1, k_1, g_2, k_2) \\
        &= f\left(
                \Rrm^{H}(\alpha^K_{\Lrm^G_{H}(\alpha^K_{g_2}(k_2))^{-1}g_1}(k_1) \Lrm^G_{H}(\alpha^K_{g_2}(k_2))^{-1} \alpha^K_{g_2}(k_2))
            \right) \xi(g_1, k_1, g_2, k_2) \\
        &= f\left(\Rrm^{H}(\alpha^K_{g_1}(k_1) \alpha^K_{g_2}(k_2))\right) \xi(g_1, k_1, g_2, k_2) \\
        &= (\tr{\alpha}^K \tensor \tr{\alpha}^K) \Delta_K \tr{\Rrm}^{H}(f) \xi(g_1, k_1, g_2, k_2).
    \end{align*}
    It remains to show \zcref{equation: bicrossed product isom} for elements of $W^*(G) \subset \hat G \bicrossl H$.
    For almost every $g \in G, k \in K$, we have
    \begin{align}\label{equation: dressing action in double matched pair}
        \begin{split}
        \beta^K_k(g)^{-1} &= \Lrm^G_{K}(k g^{-1}) = \Lrm^G_{K}(\Lrm^G_{H}(k) \Rrm^{H}(k) g^{-1}) \\
        &= \Lrm^G_{H}(k) \beta^H_{\Rrm^{H}(k)}(g)^{-1} \Lrm^G_{K}(\alpha^H_g(\Rrm^{H}(k))) \\
        &= \Lrm^G_{H}(k) \beta^H_{\Rrm^{H}(k)}(g)^{-1} \Lrm^G_{K}(\Rrm^{H}(\alpha^K_g(k))) \\
        &= \Lrm^G_{H}(k) \beta^H_{\Rrm^{H}(k)}(g)^{-1} \Lrm^G_{H}(\alpha^K_g(k))^{-1}.
        \end{split} 
    \end{align}
    We apply the left-hand side of \zcref[noname]{equation: bicrossed product isom} to $\lambda_{g_0} \tensor 1$, \(g_0 \in G\), and compute
    \begin{align*}
        &\left(\tr{\Rrm}^{H} \tensor \tr{\Rrm}^{H}\right)\left[
            \Omega_H^K
            \Delta^{H}
            (\lambda_{g_0} \tensor 1)
            \Omega_{H}^{K*}\right]
            \xi(g_1, k_1, g_2, k_2) \\
        &= \left(\tr{\Rrm}^{H} \tensor \tr{\Rrm}^{H}\right)\Delta^{H}
            (\lambda_{g_0} \tensor 1)[(\id \tensor \tr{\alpha}^K )\tilde \Ocal]_{134} \,
            \xi(\Lrm^G_H(\alpha_{g_2}^K(k_2))^{-1} g_1, k_1, g_2, k_2) \\
        &= [(\id \tensor \tr{\alpha}^K )\tilde \Ocal]_{134} \,\xi\left(
            \beta^H_{\alpha_{g_2}^H(\Rrm^H(k_2))}(g_0^{-1}) \Lrm^G_H(\alpha_{g_2}^K(k_2))^{-1} g_1,
            k_1, g_0^{-1} g_2, k_2
        \right) \\
        &= \xi\left(
            \Lrm^G_H(\alpha_{g_0^{-1} g_2}^K(k_2)) \beta^H_{\Rrm^H(\alpha^K_{g_0^{-1} g_2}(k_2))}(g_0)^{-1} \Lrm^G_H(\alpha_{g_2}^K(k_2))^{-1} g_1,
            k_1, g_0^{-1} g_2, k_2
        \right) \\
        &= \xi \left(
            \beta^{K}_{\alpha^K_{g_0^{-1} g_2}(k_2)}(g_0)^{-1} g_2, k_1, g_0^{-1} g_2, k_2
        \right) \\
        &= \Delta^K(\lambda_{g_0} \tensor 1) \xi(g_1, k_1, g_2, k_2).
    \end{align*}
    The next to last line comes from \zcref{equation: dressing action in double matched pair} with $g = g_0$ and $k = \alpha^K_{g_0^{-1} g_1}(k_1)$.
\end{proof}

\begin{remark}
    The cocycle $\Omega_H^K$ can also be written as
    \begin{align*}
        \Omega_H^K = (\id \tensor \tr{\mu} \, \tr{\Lrm}^G_K)(\hat W_G)_{134} (\id \tensor \tr{\beta}^H)(\hat W_G)_{143},
    \end{align*}
    with $\mu : G \times H \to D : \mu(g, h) = h^{-1} g$.
    This last expression also makes sense for matched pairs of \lcqgs, and it would be interesting to see if it is a unitary $2$-cocycle in this case as well.
\end{remark}

The cocycle $\Omega_H^K$ is involutive and transitive in the following sense:
\begin{proposition}\label{proposition: transitivity and reflexivity of Stachura's cocycle}
    Consider matched pairs $G \bowtie H = G \bowtie K = D$.
    Then
    \begin{equation}\label{equation: Stachura's cocycle reciprocity}
        (\tr{\Rrm}^{K} \tensor \tr{\Rrm}^{K})\left(\Omega^H_K\right)
        = \Omega_H^{K*} \in (\hat G \bicrossl H)^{\htensor 2}.
    \end{equation}
    If $G \bowtie M = D$ is a third matched pair, then
    \begin{equation}\label{equation: Stachura's cocycle transitivity}
        \Omega_H^M = (\tr{\Rrm}^{K} \tensor \tr{\Rrm}^{K})\left(\Omega_K^M\right) \Omega_H^K \in (\hat G \bicrossl H)^{\htensor 2}.
    \end{equation}
\end{proposition}
\begin{proof}
    The first equation is exactly \zcref{eq: cocycle inverse}.
    After expanding the formulas, the second equation boils down to
    \begin{align*}
        \Lrm^G_{M}(h) = \Lrm^G_{M}\left(\Lrm^G_{K}(h) \Rrm^{K}(h)\right)
        = \Lrm^G_{K}(h) \Lrm^G_{M}\left(\Rrm^{K}(h)\right).
    \end{align*}
\end{proof}

\section{Unitary dual \texorpdfstring{\(2\)}{2}-cocycles and triangular structures}\label{section: triangular structure}

We now apply the above theorem to construct unitary dual \(2\)-cocycles on semi-direct products $\Gcal = G \ltimes V$ with $V$ abelian.
We set $D := \hat V \rtimes G$.
The Fourier transform $\Fcal_V$ induces an isomorphism of \lcqgs
\begin{align*}
    \Fcal_V : W^*(\Gcal) \cong \hat G \bicrossl \hat V
\end{align*}
between $W^*(\Gcal)$ and the bicrossed product of the trivial matched pair \(\hat V \rtimes G = D\).
Given another matched pair \(G \bowtie H = D\), we can then use $\Fcal_V$ to transport $\Omega_{\hat V}^H$ to a dual unitary $2$-cocycle on $\Gcal$.
We summarise this discussion in the next corollary.

\begin{corollary}\label{corollary: unitary dual 2-cocycle from subgroup}
    Consider a semi-direct product $\Gcal = G \ltimes_{\rho} V$ with $V$ abelian, and set $D = \hat V \rtimes_{\hat \rho} G$.
    Suppose that \(G \bowtie H = D\) is a matched pair and define \(\Rrm^{\hat V} : H \to \hat V\) and \(\Lrm_H^G : \hat V \to G\) as before.
    Then the operator
    \begin{equation}\label{equation: dual unitary 2-cocycle from matched pair}
        \Omega_{\Gcal}^H := (\Fcal_V^* \tensor \Fcal_V^*) \Omega_{\hat V}^H (\Fcal_V \tensor \Fcal_V) \in W^*(\Gcal) \htensor W^*(\Gcal)
    \end{equation} 
    is a dual unitary $2$-cocycle on \(\Gcal\), where \(\Omega_{\hat V}^H \xi(g_1, \chi_1, g_2, \chi_2) = \xi(\Lrm_H^G(\hat \rho_{g_2}(\chi_2)) g_1, \chi_1, g_2, \chi_2)\) for \(\xi \in C_c(G \times \hat V \times G \times \hat V)\).
    Moreover, the map $\Rrm^{\hat V} : H \to \hat V$ is an abelian approximation of \(H\) and the associated quantization $(W^*(\Gcal), \hat \Delta^H_{\Gcal})$ is equal to the cocycle twist $(W^*(\Gcal), \Omega_{\Gcal}^H \hat\Delta_{\Gcal}(\cdot) \Omega_{\Gcal}^{H*})$.
\end{corollary}
\begin{proof}
    From the above discussion we see that $\Omega_{\Gcal}^H$ is a dual unitary $2$-cocycle on $\Gcal$.
    Moreover $\Rrm^{\hat V} : H \to \hat V$  is a $G$-equivariant measure class isomorphism because of \zcref{proposition: double matched pairs are mutually decomposable}, and hence an abelian approximation.
    We use \zcref{equation: bicrossed product isom} and compute
    \begin{align*}
        \hat \Delta^H_{\Gcal}(x)
        &= (\Fcal_{V}^* \tensor \Fcal_{V}^*) \,
            (\tr{\Rrm}^H \tensor \tr{\Rrm}^H)\left(\Delta^{H}\left(
                \tr{\Rrm}^{\hat V}
                    (\Fcal_V x \Fcal_{V}^*)
                \right)\right)
            (\Fcal_V \tensor \Fcal_V) \\
        &= (\Fcal_{V}^* \tensor \Fcal_{V}^*)
            \Omega_{\hat V}^H
            \Delta^{\hat V}(\Fcal_V x \Fcal_{V}^*) \,
            \Omega_{\hat V}^{H*}
            (\Fcal_V \tensor \Fcal_V) \\
        &= \Omega_{\Gcal}^H \hat \Delta_{\Gcal}(x) \Omega_{\Gcal}^{H*}
    \end{align*}
    for all $x \in W^*(\Gcal)$, which concludes.
\end{proof}

In \cite{bieliavskyQuantizationLocallyCompact2024}, Bieliavsky--Gayral--Neshveyev--Tuset construct a unitary dual \(2\)-cocycle \(\Omega_{\Gcal}^{\phi}\) on a semi-direct product \(\Gcal = G \ltimes_{\rho} V\) from an \emph{essentially bijective \(1\)-cocycle} \(\phi : G \to \hat V\), that is, a \(1\)-cocycle \(\phi : G \to \hat V\) which is a measure class isomorphism.
Their cocycle is given by the formula \(\Omega_{\Gcal}^{\phi} = (\Fcal_V^* \tensor \Fcal_V^*) \Omega^{\phi} (\Fcal_V \tensor \Fcal_V)\), where \(\Omega^{\phi} \in \Ucal(\Lrm^2(G \times \hat V \times G \times \hat V))\) is determined by
\begin{align*}
    \Omega^{\phi} \xi(g_1, \chi_1, g_2, \chi_2) = \xi(g_1, \chi_1, \phi^{-1}(\hat \rho_{g_1}(\chi_1)) g_2, \chi_2).
\end{align*}
Because our conventions are slightly different, the above formula does not coincide exactly with the one in \cite[Theorem~3.1]{bieliavskyQuantizationLocallyCompact2024}.
They are related by the unitary \(\theta \xi(g, \chi) = D^{1/2} \xi(g, \hat \rho_g \chi)\), where \(D\) is a Radon--Nikodym derivative.
The cocycle twist \((W^*(\Gcal), \Omega_{\Gcal}^{\phi} \Delta_{\Gcal}(\cdot) \Omega_{\Gcal}^{\phi*})\) is then isomorphic to the bicrossed product \(\hat G \bicrossl G_{\phi}\), with \(G_{\phi} = \{\phi(g) g \in \hat V \rtimes G : g \in G\}\).
In general if we consider \(\Gcal = G \ltimes_{\rho} V\) and \(D = \hat V \rtimes_{\hat \rho} G = G \bowtie H\) as in \zcref{corollary: unitary dual 2-cocycle from subgroup}, we can not hope to describe \(H \leq D\) in terms of an essentially bijective \(1\)-cocycle.
There is however a reduction procedure, which we now describe.

First, we set \(G_0 := \pi(H) \leq G\) and \(H_0 := H / (H \cap \hat V)\).
We observe that \(H \cap \hat V\) is a normal subgroup of \(\hat V \rtimes_{\hat \rho} G_0\).
Indeed, \(g \chi g^{-1} \in \hat V\) for all \(g \in G_0\), \(\chi \in \hat V\).
Since \(G_0 = \pi(H)\), there exists \(\chi_g \in \hat V\) such that \(\chi_g g \in H\).
But then \(g \chi g^{-1} = \chi_g g \chi g^{-1} \chi_g^{-1} \in H\), and \(H \cap \hat V\) is normal.
We can now define \(\hat V_0 := \hat V / (H \cap \hat V_0)\) and \(D_0 = (\hat V \rtimes_{\hat \rho} G_0) / (H \cap \hat V) = \hat V_0 \rtimes_{\hat \rho_0} G_0\), which yields the matched pairs \(D_0 = G_0 \bowtie H_0\).
The Pontryagin dual of the quotient map \(q : \hat V \to \hat V_0\) provides a closed subgroup \(V_0 \leq V\) which is preserved by \(G_0\), and \(\Gcal_0 := G_0 \ltimes_{\rho_0} V_0\) is a closed subgroup of \(\Gcal\).
The inclusion \(\Gcal_0 \subseteq \Gcal\) induces an embedding \(j : W^*(G_0) \ltimes \Lrm^{\infty}(\hat V_0) \hookrightarrow W^*(G) \ltimes \Lrm^{\infty}(\hat V)\) such that \(j(\lambda_g \tensor 1) = \lambda_g \tensor 1\) for \(g \in G_0\) and \(j(\tr{\hat \rho}_0(f)) = \tr{\hat \rho}_0 \tr{q}(f)\) for \(f \in \Lrm^{\infty}(\hat V_0)\).
\begin{proposition}
    We have \((j \tensor j)(\Omega_{\hat V_0}^{H_0}) = \Omega_{\hat V}^H\), so that \(\Omega_{\Gcal}^H\) is supported on \(\Gcal_0\) and coincides with \(\Omega_{\Gcal_0}^{H_0}\).
    Moreover \(\Lrm^{G_0}_{H_0} : \hat V_0 \to G_0\) is a measure class isomorphism and \(\phi := {\Lrm_{H_0}^{G_0}}^{-1} : G_0 \to \hat V\) is an essentially bijective \(1\)-cocycle which satisfies
    \begin{align*}
        \Omega^{\phi}_{21} = \Omega_{\hat V_0}^{H_0}.
    \end{align*}
\end{proposition}
\begin{proof}
    We let \(\Ocal_0 \xi(g, \chi) := \xi(\Lrm^{G_0}_{H_0}(\chi) g, \chi)\), so that \(\Omega_{\hat V_0}^{H_0} = [(\id \tensor \tr{\hat \rho}_0) \Ocal_0]_{134}\).
    Then
    \begin{align*}
        (j \tensor j) \Omega_{\hat V_0}^{H_0} \xi(g_1, \chi_1, g_2, \chi_2) = \xi(\Lrm^{G_0}_{H_0}(q(\hat \rho_{g_2}(\chi_0))) g_1, \chi_1, g_2, \chi_2).
    \end{align*}
    Now clearly \(\Lrm^G_H(\hat V) = \pi(H) = G_0\) and hence \(\Lrm^G_H = \Lrm^{G_0}_H\), where \(\Lrm^{G_0}_H\) comes from the matched pair \(\hat V \rtimes G_0 = G_0 \bowtie H\).
    Moreover if \(\Lrm^{G_0}_H(\chi)^{-1} \chi \in H\) for \(\chi \in \hat V\) and \(\chi_0 \in H \cap \hat V\), then \(\Lrm^{G_0}_H(\chi)^{-1} \chi \chi_0 = \Lrm^{G_0}_H(\chi)^{-1} (\chi + \chi_0) \in H\).
    Hence \(\Lrm^{G_0}_H(\chi) = \Lrm^{G_0}_H(\chi + \chi_0)\) for all \(\chi_0 \in H \cap \hat V\), and \(\Lrm^{G_0}_H(\chi) = \Lrm^{G_0}_{H_0}(q(\chi))\).
    We can now conclude that
    \begin{align*}
        (j \tensor j) \Omega_{\hat V_0}^{H_0} \xi(g_1, \chi_1, g_2, \chi_2) &= \xi(\Lrm^{G_0}_{H_0}(q(\hat \rho_{g_2}(\chi_0))) g_1, \chi_1, g_2, \chi_2) \\
        &= \xi(\Lrm^{G}_{H}(\hat \rho_{g_2}(\chi_0)) g_1, \chi_1, g_2, \chi_2) \\
        &= \Omega_{\hat V}^H \xi(g_1, \chi_1, g_2, \chi_2).
    \end{align*}

    Write \(\pi_0 : D_0 = \hat V_0 \rtimes G_0 \to G_0\) for the quotient map.
    By construction \(\pi_0|_{H_0} : H_0 \to G_0\) is an isomorphism, and hence \(H_0 = \{\phi_0(g) g : g \in G_0\}\) for a continuous \(1\)-cocycle \(\phi_0 : G_0 \to \hat V_0\).
    Since \(D_0 = G_0 \bowtie H_0\) is a matched pair, \(\phi_0\) must be a measure class isomorphism \cite[Lemma~1.3]{bieliavskyQuantizationLocallyCompact2024}.
    However we also have \(H_0 = \{(-\chi) \Lrm^{G_0}_{H_0}(\chi) : \chi \in \hat V_0\}\).
    In particular \(\Lrm^{G_0}_{H_0}(\chi) = \phi_0^{-1}(-\chi)\) is a measure class isomorphism.
    Finally, \(\phi := -\phi_0 = {\Lrm^{G_0}_{H_0}}^{-1}\) is also an essentially bijective \(1\)-cocycle, and
    \begin{align*}
        \Omega^{\phi}_{21}\xi(g_1, \chi_1, g_2, \chi_2) = \xi(\phi^{-1}(\hat \rho_{g_2}(\chi_2)) g_1, \chi_1, g_2, \chi_2) = \Omega_{\hat V_0}^{H_0} \xi(g_1, \chi_1, g_2, \chi_2).
    \end{align*}
\end{proof}

\zcref[S]{corollary: unitary dual 2-cocycle from subgroup} is not more general than \cite{bieliavskyQuantizationLocallyCompact2024}.
We end this section by combining \zcref{prop: structure of coboundary lie bialgs of TT,corollary: unitary dual 2-cocycle from subgroup} into a general strategy to quantize triangular Poisson--Lie groups of translation type.
In this case \(V\) will be a finite dimensional real vector space, and hence we identify \(\hat V\) with \(V^*\).
\begin{corollary}\label{corollary: 2-cocycle from triangular Lie bialgebra of translation type}
    Let $(\Gfr = \gfr \ltimes V, r = r_{V,\gfr} + r_{\gfr,V})$ be a triangular Lie bialgebra of translation type.
    Then $\hfr = \{\xi + r^{\sharp}(\xi) : \xi \in V^*\} \subset \dfr := \gfr \ltimes V^*$ is a Lie subalgebra of $\dfr$.
    Suppose there exists a Poisson--Lie group $\Gcal = G \ltimes_{\rho} V$ integrating $\Gfr$ and a Lie subgroup $H \leq V^* \rtimes_{\rho^*} G =: D$ integrating $\hfr \leq \dfr = \Lie(D)$ such that $G \bowtie H = D$ forms a matched pair.
    Then the operator
    \[
        \Omega_\Gcal := (\Fcal_V^* \tensor \Fcal_V^*) \Omega_{V^*}^H (\Fcal_V \tensor \Fcal_V) \in W^*(\Gcal)^{\htensor 2}
    \]
    is a unitary dual $2$-cocycle on $\Gcal$.
    Moreover the map $\Rrm^{V^*} : H \to V^*$ is an abelian approximation of \(H\), and the associated quantization \((W^*(\Gcal), \hat \Delta^H_{\Gcal})\) of \((W^*(\Gcal), \hat \Delta_{\Gcal})\) coincides with the cocycle twist \((W^*(\Gcal), \Omega_{\Gcal} \hat \Delta_{\Gcal}(\cdot) \Omega_{\Gcal}^*)\).
\end{corollary}

\begin{example}
    Let \(\pfr = \so(1,3) \ltimes \R^4\) denote the Poincaré Lie algebra with generators \(M_{\mu\nu}\) and \(P_{\mu}\), and suppose we have a triangular \(r\)-matrix of the form
    \begin{align*}
        r = \frac{-1}{2} \omega^{\mu \rho \sigma} P_{\mu} \wedge M_{\rho \sigma} \in \pfr \wedge \pfr.
    \end{align*}
    Then \((\pfr, r)\) is a triangular Lie bialgebra of translation type by \zcref{prop: coboundary of TT}.
    The isomorphism classes of such \(r\) have been classified by Zakrzewski \cite{zakrzewskiPoissonStructuresPoincare1997}, see also Tolstoy for minor corrections \cite{tolstoyTwistedQuantumDeformations2008}.
    Mercati has also investigated these \(r\)-matrices for applications in physics and refers to them as the T-Poincaré models \cite{mercatiTMinkowski_I_2024,mercatiTMinkowski_II_2024}.
    It turns out that all of the T-Poincaré models can be quantized using \zcref{corollary: 2-cocycle from triangular Lie bialgebra of translation type}.
    That is, there exists a Lie subgroup \(H \leq D = \R^{4*} \rtimes \SO(1,3)\) integrating \(\hfr = \{\xi + r^{\sharp}(\xi) : \xi \in \R^{4*}\} \leq \dfr\) such that \(D = \SO(1,3) \bowtie H\) is a matched pair.
\end{example}

\section{Quasi-triangular structures and the global \texorpdfstring{\(\Rcal\)}{R}-matrix}\label{section: quantum R-matrix}

Suppose that \((\Gfr = \gfr \ltimes \hfr^*_{\ab}, r = r_{\gfr,\hfr^*} + r_{\hfr^*,\gfr})\) is a quasi-triangular Lie bialgebra of translation type and set \(\pfr_{\pm} := \{Y - r_{\pm}^{\sharp}(Y) : Y \in \hfr\}\).
Then \(\pfr_+\) and \(\pfr_-\) are ideals in \(\dfr\) which commute with each other, as we have seen in \zcref{prop: structure of coboundary lie bialgs of TT}.
Since \(\Gfr\) is quasi-triangular, we expect the quantization of an associated Poisson--Lie group to admit a quantum \(R\)-matrix, the construction of which will be the focus of this section.
The group theoretic analogue of all of this data are matched pairs of Lie groups
\begin{align*}
    D = G \bowtie H = G \ltimes P_+ = G \ltimes P_-
\end{align*}
such that \(P_+, P_- \leq D\) commute with each other.
It turns out that \(H\) is not necessary in the construction of this quantum \(R\)-matrix, and we first focus on the semi-direct products \(D = G \ltimes P_+ = G \ltimes P_-\).

To simplify the notations, we use \(+\) or \(-\) to refer to \(P_+\) or \(P_-\) in subscripts and superscripts.
For example, we write \(\Omega^-_+\) for \(\Omega^{P_-}_{P_+}\) or \(\Delta^{+}\) for \(\Delta^{P_+}\).

\begin{theorem}\label{theorem: quantum R-matrix from Stachura's cocycle}
    Consider semi-direct products \(D = G \ltimes P_+ = G \ltimes P_- = D\) of \lcgs such that $[P_+, P_-] = 0$ in $D$.
    Then Stachura's cocycle \(\Omega_+^- \in \hat G \bicrossl P_+\) is a quantum \(R\)-matrix, where we use the notations described above.
    In other words, $\Omega_{+}^{-}$ satisfies
    \begin{align}\label{eq: coproduct flip}
        \Omega_{+}^{-} \Delta^{+}(x) {\Omega_{+}^{-*}} = \Delta^{+\op}(x)
    \end{align} 
    for all $x \in \hat G \bicrossl P_+$, as well as the bicharacter equations
    \begin{align*}
        \left(\Delta^{+} \tensor \id\right)\left(\Omega_{+}^{-}\right) &= \left(\Omega_{+}^{-}\right)_{1256} \left(\Omega_{+}^{-}\right)_{3456}; \\
        \left(\id \tensor \Delta^{+}\right)\left(\Omega_{+}^{-}\right) &= \left(\Omega_{+}^{-}\right)_{1256} \left(\Omega_{+}^{-}\right)_{1234}.
    \end{align*}
\end{theorem}
\begin{proof}
    By \zcref{theorem: Stachura's cocycle}, we know that
    \begin{align*}
        {\Omega_{+}^{-}} \Delta^{+}(x) {\Omega_{+}^{-*}} = \left(\tr{\Rrm}^{-} \tensor \tr{\Rrm}^{-}\right) \Delta^{-}\tr{\Rrm}^{+}(x).
    \end{align*}
    Since $P_+$ and $P_-$ are normal subgroups, the dressing actions $\beta^{+}$ and $\beta^{-}$ are trivial.
    Therefore \(\Delta^{\pm}(\lambda_{g_0} \tensor 1) = \lambda_{g_0} \tensor 1 \tensor \lambda_{g_0} \tensor 1\) and we have
    \begin{align*}
        \Omega_{+}^{-} \Delta^{+}(\lambda_{g_0} \tensor 1)\Omega_{+}^{-*}
        &= \left(\tr{\Rrm}^{-} \tensor \tr{\Rrm}^{-}\right)\Delta^{-}\tr{\Rrm}^{+}(\lambda_{g_0} \tensor 1) \\
        &= \left(\tr{\Rrm}^{-} \tensor \tr{\Rrm}^{-}\right) (\lambda_{g_0} \tensor 1 \tensor \lambda_{g_0} \tensor 1) \\
        &= \lambda_{g_0} \tensor 1 \tensor \lambda_{g_0} \tensor 1 \\
        &= \Delta^{+\op}(\lambda_{g_0} \tensor 1).
    \end{align*}
    It remains to verify \zcref{eq: coproduct flip} for elements \(\tr{\alpha}^{+}(f)\), \(f \in \Lrm^{\infty}(P_+)\).
    We have 
    \begin{align*}
        {\Omega_{+}^{-}} \Delta^{+}(\tr{\alpha}^{+}(f)) {\Omega_{+}^{-*}}
        = \left(\tr{\Rrm}^{-} \tensor \tr{\Rrm}^{-}\right) \Delta^{-} \tr{\Rrm}^{+} \tr{\alpha}^{+}(f)
        = \left(\tr{\alpha}^{+} \tensor \tr{\alpha}^{+}\right) \left(\tr{\Rrm}^{-} \tensor \tr{\Rrm}^{-}\right) \Delta_{P_{-}} \tr{\Rrm}^{+}(f).
    \end{align*}
    Because $P_+$ and $P_-$ commute with each other, we observe that
    \begin{align*}
        \Rrm^{+}\left(\Rrm^{-}(p_1) \Rrm^{-}(p_2)\right)
        &= \Rrm^{+}\left(p_1 \Rrm^{-}(p_2)\right)
        = \Rrm^{+}\left(\Rrm^{-}(p_2) p_1\right) \\
        &= \Rrm^{+}(p_2 p_1)
        = p_2 p_1
    \end{align*}
    for any $p_1, p_2 \in P_+$.
    Therefore
    \begin{align*}
        \left(\tr{\alpha}^{+} \tensor \tr{\alpha}^{+}\right) \left(\tr{\Rrm}^{-} \tensor \tr{\Rrm}^{-}\right) \Delta^{-} \tr{\Rrm}^{+}(f)
        = \left(\tr{\alpha}^{+} \tensor \tr{\alpha}^{+}\right) \Delta^{+\op}(f)
        = \Delta^{+\op}\left(\tr{\alpha}^{+}(f)\right).
    \end{align*}
    We now verify the bicharacter equations.
    Define the unitary operator \(\Ocal \in W^*(G) \tensor \Lrm^{\infty}(P_+)\) by \(\Ocal \xi(g, p) := \xi(\Lrm^G_-(p) g, p)\), so that \(\Omega^-_+ = (\id \tensor \tr{\alpha}^+)(\Ocal)_{134}\).
    Clearly \((\hat \Delta_G \tensor \id)\Ocal = \Ocal_{13} \Ocal_{23}\), and we have
    \begin{align*}
        (\Delta^{+} \tensor \id)\left[(\id \tensor \tr{\alpha}^{+})(\Ocal)\right]_{134}
        = \tr{\alpha}_5^{+} \big[(\hat \Delta_G \tensor \id)(\Ocal)\big]_{135} 
        = \tr{\alpha}_5^{+} (\Ocal_{15} \Ocal_{35})
        = \left(\Omega^{-}_{+}\right)_{1256} \left(\Omega^{-}_{+}\right)_{3456}.
    \end{align*}
    Since \(P_-\) is a normal subgroup of \(D\), the map \(\Lrm^G_- : D \to G\) is a group homomorphism.
    In particular we see that
    \begin{align*}
        (\id \tensor \Delta_{P_+})(\Ocal)(\xi)(g, p_1, p_2)
        = \xi(\Lrm^{G}_-(p_1 p_2) g, p_1, p_2)
        = \xi(\Lrm^G_-(p_1) \Lrm^G_-(p_2) g, p_1, p_2)
        = \Ocal_{13} \Ocal_{12} \xi(g, p_1, p_2).
    \end{align*}
    We can finally compute
    \begin{align*}
        (\id \tensor \Delta^+) \left[(\id \tensor \tr{\alpha}^+)(\Ocal)\right]_{134}
        &= \left[(\id \tensor \tr{\alpha}^+ \tensor \tr{\alpha}^+)(\id \tensor \Delta_{P_+})\Ocal\right]_{13456} \\
        &= \left[(\id \tensor \tr{\alpha}^+ \tensor \tr{\alpha}^+)\Ocal_{13} \Ocal_{12}\right]_{13456} \\
        &= \left(\Omega_+^-\right)_{1256} \left(\Omega_+^-\right)_{1234}.
    \end{align*}
\end{proof}

Next, we want to give a descriptions of those closed normal subgroups \(P_- \leq D = G \ltimes P_+\) which commute with \(P_+\) and form matched pairs \(D = P_- \bowtie G\).
In this case we can write \(P_- = \{\Lrm^G_-(p)^{-1} p : p \in P_+\}\).
We have already seen that \(\Lrm^G_- : P_+ \to G\) is a Borel group homomorphism, which is automatically continuous since both \(P_+\) and \(G\) are Polish groups \cite[Theorem~9.10]{kechrisClassicalDescriptiveSet1995}.
From the normality of \(P_-\), we note that
\begin{align*}
    g \Lrm^G_-(p)^{-1} p g^{-1} = g \Lrm^G_{-}(p) g^{-1} \alpha_g(p) \in P_- && \text{for all } g \in G, p \in P_+,
\end{align*}
and thus \(\Lrm^G_-(\alpha_g(p)) = g \Lrm^G_-(p) g^{-1}\).
Moreover because \(P_+\) and \(P_-\) commute with each other, we observe that
\begin{align*}
    \Lrm^G_-(p_1)^{-1} p_1 p_2 = p_2 \Lrm^G_-(p_1)^{-1} p_1 = \Lrm^G_-(p_1)^{-1} \alpha_{\Lrm^G_-(p_1)}(p_2) p_1 && \text{for all } p_1, p_2 \in P_+,
\end{align*}
which is equivalent to \(\alpha_{\Lrm^G_-(p_1)}(p_2) = p_1 p_2 p_1^{-1}\).
Conversely, suppose we have a continuous group homomorphism \(\del : P_+ \to G\) which satisfies \(\del(\alpha_g(p)) = g \del(p) g^{-1}\) and \(\alpha_{\del(p_1)}(p_2) = p_1 p_2 p_1^{-1}\).
Since \(D = P_+ \rtimes_{\alpha} G\) is a semi-direct product, the map \(G \times P_+ \to D : (g, p) \mapsto gp\) is a homeomorphism.
Therefore the map \(T : D \to D\) defined by \(T(gp) := g \del(p) p\) for all \(g \in G, p \in P_+\) is continuous, and \(P_= := \{\del(p)^{-1} p : p \in P_+\} = T^{-1}(P_+)\) is closed.
We note that for all \(p, p_1, p_2 \in P_+\), we have
\begin{align*}
    (\del(p)^{-1} p)^{-1} = p^{-1} \del(p) = \del(p) \alpha_{\del(p)}(p^{-1}) = \del(p^{-1})^{-1} p^{-1} \in P_-
\end{align*}
and
\begin{align*}
    \del(p_1)^{-1} p_1 \del(p_2)^{-1} p_2 = \del(p_2 p_1)^{-1} p_2 p_1 \in P_-,
\end{align*}
so that \(P_- \leq D\) is a closed subgroup.
Moreover \(P_-\) is normal since \(g \del(p)^{-1} p g^{-1} = \del(\alpha_g(p))^{-1} \alpha_g(p)\) for all \(g \in G\), and \(P_+\), \(P_-\) commute with each other because
\begin{align*}
    p_1 \del(p_2)^{-1} p_2 = \del(p_2)^{-1} \alpha_{\del(p_2)}(p_1) p_2 = \del(p_2)^{-1} p_2 p_1.
\end{align*}
A continuous group homomorphism \(\del : P_+ \to G\) which is \(G\)-equivariant and satisfies the \emph{Peiffer identity} \(\alpha_{\del(p_1)}(p_2) = p_1 p_2 p_1^{-1}\) is called a \emph{crossed module} of \lcgs.
We have thus shown the following proposition.

\begin{proposition}\label{prop: commuting normal subgroups are crossed modules}
    Let $D = P_+ \rtimes_{\alpha} G$ be a semi-direct product of \lcgs.
    Then there is a bijection between the set of normal subgroups \(P_- \leq D\) which commute with \(P_+\) and the set of continuous crossed modules \(\del : P_+ \to G\).
    Under this identification, we have
    \begin{align*}
        P_- = \{\del(p)^{-1} p : p \in P_+\}.
    \end{align*}
\end{proposition}

It was already known to Bantay that a crossed module of finite group \(\del : P \to G\) admits a braided monoidal category \(\Ccal\) of representations \cite{bantayCharactersCrossedModules2010}, and Aubril computed in his Master's thesis that \(\Ccal\) is equivalent to the module category of the quasi-triangular Hopf algebra \(\C[G] \bicrossl \C^G\), where \(\C[G]\) denotes the (complex) group algebra of \(G\) and \(\C^G\) the algebra of functions \(G \to \C\) with point-wise multiplication \cite{aubrilRibbonCategoryRepresentations2026}.
\zcref[S]{theorem: quantum R-matrix from Stachura's cocycle}  extends this construction to crossed modules of \lcgs when working over \(\C\).

\begin{example}
    Let \(P\) be a \lcg equipped with the conjugation action \(c : P \times P \to P\).
    Then \(\del = \id_P\) is a crossed module.
    The bicrossed product \(\hat P \bicrossl_c P\) is isomorphism to the dual \(\widehat{\Dcal}(P)\) of the quantum double of \(P\) \cite[Proposition~6.1]{massarPFTBicrossed25}, and the quantum \(R\)-matrix on \(\hat P \bicrossl_c P\) corresponds to the quantum \(R\)-matrix of the quantum double.
\end{example}

\begin{example}\label{example: normal subgroup}
    We can generalise the above example as follows:
    Let \(G\) be a \lcg and \(P \leq G\) a closed normal subgroup.
    Then the inclusion \(P \hookrightarrow G\) is a crossed module, and the bicrossed product \(\hat G \bicrossl P\) is quasi-triangular.
\end{example}

\begin{example}
    Let \(P\) be a connected and simplify connected Lie group with Lie algebra \(\pfr\).
    Then \(\Aut(P) \cong \Aut(\pfr)\) is also a Lie group.
    In particular the conjugation action \(c : P \to \Aut(P)\) is a locally compact crossed module, and the bicrossed product \(\widehat{\Aut}(P) \bicrossl P\) is quasi-triangular.
\end{example}

We now return to the discussion at the beginning of this section and reintroduce the matched pair \(D = G \bowtie H\).
Since \(\tr{\Rrm}^+ : \hat G \bicrossl H \to (\hat G \bicrossl P_+)_{\Omega_+^H}\) is an isomorphism, we can twist the quantum \(R\)-matrix \(\Omega_+^- \in \hat G \bicrossl P_+\) to obtain a quasi-triangular structure on \(\hat G \bicrossl H\).
\begin{corollary}\label{corollary: global R-matrix}
    Consider matched pairs \(D = G \bowtie H = G \ltimes P_+ = G \ltimes P_-\) such that \(P_+\), \(P_-\) commute with each other.
    Then the bicrossed product $\hat G \bicrossl H$ admits the quantum \(R\)-matrix
    \begin{equation}\label{equation: global R-matrix}
        \Rcal_H = \left(\Omega_{H}^{+}\right)^*_{21}\, \Omega_H^{-}.
    \end{equation}
\end{corollary}
\begin{proof}
    As we have discussed, \(\Rcal_H = (\tr{\Rrm}^+ \tensor \tr{\Rrm}^+) \left(\left(\Omega_+^H\right)_{21} \Omega_+^- \Omega_+^{H*}\right)\) is a quantum \(R\)-matrix for \(\hat G \bicrossl H\).
    We apply \zcref{proposition: transitivity and reflexivity of Stachura's cocycle} and compute
    \begin{align*}
        \Rcal_H = (\tr{\Rrm}^+ \tensor \tr{\Rrm}^+) \left(\left(\Omega_+^H\right)_{21} \Omega_+^- \Omega_+^{H*}\right) 
        = \left(\Omega_H^{+}\right)^*_{21} \Omega_{H}^{-} \left(\Omega_H^+\right)^* \Omega_H^+ 
        = \left(\Omega_H^{+}\right)^{*}_{21} \Omega_{H}^{-}.
    \end{align*}
\end{proof}

\begin{example}\label{ex: skew brace}
    Let \(H\), \(N\) be finite groups together with a left action by automorphisms \(\alpha : H \times N \to N\) and a bijective \(1\)-cocycle \(\eta : H \to N\).
    This data is equivalent to that of a \emph{skew brace} \cite{vendraminSkewBracesBrief2024}.
    We write \(c : N \times N \to N : c_{n_1}(n_2) := n_1 n_2 n_1^{-1}\) for the conjugation action.
    Then \(c : N \to \Aut(N)\) is a crossed module and hence \(N_- := \{n^{-1} c_n : n \in N\}\) is a normal subgroup of \(D := N \rtimes \Aut(N)\) which commutes with \(N\) by \zcref{prop: commuting normal subgroups are crossed modules}.
    We can define an injective group homomorphism \(j : H \to D : j(h) := \eta(h) \alpha_h\).
    Then \(D = j(H) \bowtie \Aut(N)\) forms a matched pair and we may apply \zcref{corollary: global R-matrix}
\end{example}

\begin{example}
    We now generalise \zcref{ex: skew brace} to the locally compact setting.
    Consider \lcgs \(H\), \(N\) together with a left action by automorphisms \(\alpha : H \times N \to N\) and an essentially bijective \(1\)-cocycle \(\eta : H \to N\).
    We let \(Z := Z(N)\) be for the centre of \(N\) and write \(\cj{n} \in N/Z\) for the equivalence class of \(n \in Z\).
    We will use \(G := N/Z \rtimes_{\alpha} H\) instead of \(\Aut(N)\) since \(\Aut(N)\) may fail to be locally compact in general.
    We note that \(G\) acts on \(N\) by \(\phi_{\cj{n}_1 h}(n_2) := n_1 \alpha_h(n_2) n_1^{-1}\) for \(n_1, n_2 \in N\), \(h \in H\), and we set \(D := N \rtimes_{\rho} G\).
    The quotient map \(N \to N/Z \subset G\) is a crossed module and hence \(N_- := \{n^{-1} \cj{n} : n \in N\} \subset D\) is a normal subgroup of \(D\) which commutes with \(N\).
    We define \(j : H \to D : j(h) := \eta(h) h\).
    Then \(D = j(H) \bowtie G\) is a matched pair and we may apply \zcref{corollary: global R-matrix}.
\end{example}

\begin{remark}\label{rk: global R-matrix}
    Consider matched pairs \(D = G \bowtie H = G \ltimes P_+ = G \ltimes P_-\) as in \zcref{corollary: global R-matrix} and write \(\alpha : G \times H \to H\) for the dressing transformation of \(D = G \bowtie H\).
    The global \(\Rcal\)-matrix of Weinstein and Xu \cite{weinsteinClassicalSolutionsQYBE1992} is the subspace
    \begin{align*}
        \Rcal = \left\{
            \left(
                \Lrm^G_{-}(h_2)^{-1}, h_1, 
                \Lrm^G_{+}\left(\alpha_{\Lrm^G_{-}(h_2)^{-1}}(h_1)\right), h_2
            \right)
            : h_1, h_2 \in H \right\} \subseteq G \times H \times G \times H.
    \end{align*}
    The dressing transformation \(\alpha\) determines a Borel action groupoid \(G \times H \rightrightarrows H\) whose product is given by
    \begin{align*}
        (g_1, h_1) *_{\alpha} (g_2, h_2) := (g_1 g_2, h_2) && \text{whenever } h_1 = \alpha_{g_2}(h_2).
    \end{align*}
    Then $\Rcal$ determines a unitary operator $\underline{\Rcal} \in \Ucal(\Lrm^2(G \times H \times G \times H))$ by
    \begin{align*}
        \underline{\Rcal}^*\xi(g_1, h_1, g_2, h_2) &= \xi\left(\Rcal *_{\alpha} (g_1, h_1, g_2, h_2)\right) \\
        &= \xi\left(
                \Lrm^G_{-}(
                        \alpha_{g_2}(h_2)
                    )^{-1} g_1,
                h_1,
                \Lrm^G_{+}\left(
                    \alpha_{{\Lrm}^{G}_{-}(\alpha_{g_2}(h_2))^{-1} g_1}(h_1)
                    \right) g_2,
                h_2
            \right) \\
        &= \left(\Omega^-_H\right)^* \left(\Omega^+_H\right)_{21} \xi(g_1, h_1, g_2, h_2) \\
        &= \Rcal_H^* \xi(g_1, h_1, g_2, h_2),
    \end{align*}
    and we recover the quantum $R$-matrix of \zcref{corollary: global R-matrix}.
\end{remark}

Combining everything together leads a quantization scheme for quasi-triangular Lie bialgebras of translation type for which \(\pfr_+\) is an exponential Lie algebra.
Indeed, consider a quasi-triangular Lie bialgebra of translation type \((\Gfr = \gfr \ltimes \hfr^*_{\ab}, r = r_{\gfr,\hfr^*} + r_{\hfr^*,\gfr})\) and suppose we can integrate the Lie algebra decompositions
\begin{align*}
    \dfr = \gfr + \hfr = \gfr \ltimes \pfr_+ = \gfr \ltimes \pfr_-
\end{align*}
of \zcref{prop: structure of coboundary lie bialgs of TT} to matched pairs of Lie groups
\begin{align*}
    D = G \bowtie H = P_+ \rtimes G = P_- \rtimes G.
\end{align*}
Then \(\Ad_G \pfr_+ = \pfr_+\), so that \(G\) acts on \(\pfr_+\).
We write \(\pi_\hfr : \dfr \to \hfr\) for the projection induced by the decomposition \(\dfr = \gfr + \hfr\) and transport the action \(\Ad : G \times \pfr_+ \to \pfr_+\) to an action \(\lambda : G \times \hfr \to \hfr\) via \(\pi_{\hfr}\).
That is, \(\lambda_g(Y) := \pi_{\hfr}(\Ad_g Y)\) for all \(g \in G\), \(Y \in \hfr\).
We write \(\rho : \hfr^* \times G \to \hfr^*\) for the dual right action and set \(\Gcal = G \ltimes_{\rho} \hfr^*\).
If \(P_+\) is an exponential Lie group then \(\log_+ := \exp_+^{-1} : P_+ \to \pfr_+\) is a \(G\)-equivariant measure class isomorphism, and we obtain the following statement.

\begin{corollary}\label{cor: quantization of quasi-triangular PL of TT}
    Consider a quasi-triangular Lie bialgebra of translation type \((\Gfr = \gfr \ltimes \hfr^*_{\ab}, r = r_{\gfr,\hfr^*} + r_{\hfr^*,\gfr})\) and suppose we can integrate \(\dfr = \gfr + \hfr = \gfr \ltimes \pfr_+ = \gfr \ltimes \pfr_-\) to matched pairs \(D = G \bowtie H = P_+ \rtimes G = P_- \rtimes G\) such that \(P_+\), \(P_-\) are exponential Lie groups which commute with each other in \(D\).
    Then the map
    \begin{align*}
        \eta_H := \pi_{\hfr} \log_+ \Rrm^+ : H \to P_+ \to \pfr_+ \to \hfr
    \end{align*}
    is an abelian approximation of \(H\).
    Moreover the associated quantization \((W^*(\Gcal), \hat \Delta_{\Gcal}^H)\) of \((W^*(\Gcal), \hat \Delta_{\Gcal})\) admits the quantum \(R\)-matrix
    \begin{align*}
        \Rcal_{\Gcal} := (\Fcal_H \tensor \Fcal_H)\left(\left(\Omega^+_H\right)^*_{21} \Omega^-_H\right).
    \end{align*}
\end{corollary}
\begin{proof}
    We know that \(\Rrm^+ : H \to P_+\) is a \(G\)-equivariant measure class isomorphism by \zcref{proposition: double matched pairs are mutually decomposable}, and hence \(\eta_H\) is an abelian approximation.
    The result is then immediate from \zcref{corollary: global R-matrix} and the isomorphism \(\Fcal_H : \hat G \bicrossl H \to (W^*(\Gcal), \hat \Delta_{\Gcal}^H)\).
\end{proof}

\begin{example}
    Let \(\mu : \hfr \to \gfr\) be a crossed module of finite dimensional Lie algebras.
    We have seen in \zcref{example: crossed module of lie algs} that \(\Gfr = \gfr \ltimes \hfr^*_{\ab}\) is a quasi-triangular Lie bialgebra of translation type with \(r\)-matrix
    \begin{align*}
        r = \sum_{i = 1}^n Y_i^* \tensor \mu(Y_i),
    \end{align*}
    where \(\{Y_1, \dots, Y_n\} \subset \hfr\) is a basis and \(\{Y_1^*, \dots, Y_n^*\} \subset \hfr^*\) denotes its dual basis.
    The corresponding double Lie algebra is a semi-direct product \(\dfr = \gfr \ltimes \hfr\) and the ideals \(\pfr_{\pm}\) are given by
    \begin{align*}
        \pfr_+ &= \{Y - r_+^{\sharp}(Y) : Y \in \hfr\} = \{Y - \mu(Y) : Y \in \hfr\}; \\
        \pfr_- &= \{Y - r_-^{\sharp}(Y) = Y : Y \in \hfr\} = \hfr.
    \end{align*}
    In particular if \(\hfr\) is an exponential Lie algebra and we consider the connected and simply connected Lie groups \(G\), \(H\) integrating \(\gfr\), \(\hfr\), then all of the hypotheses of \zcref{cor: quantization of quasi-triangular PL of TT} are satisfied.
\end{example}

\begin{example}
    Let \((V, [-, -], \{-, -\}, \triangleright)\) be a post-Lie algebra and set \(\hfr = (V, [-,-])\), \(\nfr = (V, \{-, -\})\), \(\gfr = \der(\nfr)\), \(L_X = X \triangleright \cdot \in \gfr\) for \(X \in V\) as in \zcref{example: post-Lie algebra}.
    We have seen that \(\Gfr = \gfr \ltimes \nfr^*_{\ab}\) is a quasi-triangular Lie bialgebra of translation type with \(r\)-matrix
    \begin{align*}
        r = \sum_{i = 1}^n Y_i^* \wedge L_{Y_i} + Y_i^* \tensor \ad^{\nfr}_{Y_i},
    \end{align*}
    where \(\{Y_1, \dots, Y_n\} \subset \hfr\) is a basis and \(\{Y_1^*, \dots, Y_n^*\} \subset \hfr^*\) denotes the dual basis.
    The corresponding double Lie algebra is \(\dfr = \gfr \ltimes \nfr = \gfr + j(\hfr)\), where \(j(Y) = Y + L_Y\).
    The ideals \(\pfr_+\), \(\pfr_-\) are given by
    \begin{align*}
        \pfr_+ &= \{j(Y) - r^{\sharp}_+(Y) : Y \in \hfr\} = \{Y - \ad^{\nfr}_Y : Y \in \hfr\}; \\
        \pfr_- &= \{j(Y) - r^{\sharp}_-(Y) : Y \in \hfr\} = \{Y : Y \in \hfr\} = \nfr.
    \end{align*}
    We suppose that both \(\nfr\) and \(\hfr\) are nilpotent, and write \(N\), \(H\), and \(G\) for the connected and simply connected Lie groups integrating \(\nfr\), \(\hfr\), and \(\gfr\).
    If all of the derivations \(L_Y\), \(Y \in \hfr\) are nilpotent, then the action of \(H\) on \(N\) is simply transitive by \cite[Theorem~2.15]{burdeAffineActionsLie2012}.
    In particular we have a matched pair \(D = G \ltimes N = G \bowtie H\), and all of the hypotheses of \zcref{cor: quantization of quasi-triangular PL of TT} are satisfied.
\end{example}

\subsection*{Acknowledgements}
I am very grateful for the continuous and heartwarming support of my adviser Pierre Bieliavsky, and to Victor Gayral for his many comments and recommendations while writing this paper.
I would also like to thank Kenny De Commer for pointing out the importance of \zcref{proposition: double matched pairs are mutually decomposable}, and Ony Aubril for suggesting \zcref{example: normal subgroup}.
Many of these ideas were first developed while trying to quantize the Poincaré group, a problem which was suggested to me by Valentine Maris.
A. Massar is a FRIA grantee of the Fonds de la Recherche Scientifique -- FNRS.

\subsection*{AI usage disclosure}
The author believes that large AI companies pose real threats to our general well being, and raise serious concerns, including but not limited to questions of privacy, mass surveillance, warfare, the environment, the respect of democratic processes at the local, national, and international levels, or the spread of scams and disinformation.
Therefore it is the author's commitment to exclusively use these companies models to search for results in the existing mathematics literature.
While conducting this research, LLMs (Claude, Opus 5.5) were used only once to find reference \cite[Theorem~9.10]{kechrisClassicalDescriptiveSet1995}.

\printbibliography

\end{document}